\documentclass[11pt,a4paper]{article}
\usepackage[margin=25mm,top=24mm,bottom=24mm]{geometry}
\usepackage{fontspec}
\usepackage{amsmath,amssymb,amsthm}
\usepackage{mathrsfs}
\usepackage[unicode,hidelinks]{hyperref}
\hypersetup{pdftitle={A locally reflexive and nonexact reduced group C*-algebra},pdfauthor={Yafei Zhao and Zhe Dong},pdfsubject={Local reflexivity and exactness for reduced group C*-algebras}}
\newtheorem{thm}{Theorem}[section]
\newtheorem{lem}[thm]{Lemma}
\newtheorem{prop}[thm]{Proposition}

\newtheorem{rem}[thm]{Remark}
\numberwithin{equation}{section}
\newcommand{\G}{G_0}
\newcommand{\U}{\mathcal U}
\newcommand{\Cc}{\mathcal C}
\newcommand{\Nbh}{\mathcal N}

\newcommand{\minT}{\otimes_{\min}}
\newcommand{\maxT}{\otimes_{\max}}
\DeclareMathOperator{\rank}{rank}
\DeclareMathOperator{\supp}{supp}

\DeclareMathOperator{\diam}{diam}

\title{\bfseries A locally reflexive and nonexact\\reduced group \(\boldsymbol{C^*}\)-algebra}
\author{Yafei Zhao and Zhe Dong\thanks{Corresponding author.}}
\date{}

\begin{document}
\maketitle
\begin{abstract}
We construct a finitely presented discrete group \(\Gamma\) whose word metric admits no coarse embedding into a Hilbert space and whose reduced group \(C^*\)-algebra \(C_r^*(\Gamma)\) is locally reflexive and nonexact.
Thus \(C_r^*(\Gamma)\) answers in the negative both Kirchberg's question~(a), whether every locally reflexive \(C^*\)-algebra is exact, and his special question whether the reduced group algebra of every such Gromov example fails local reflexivity.
\end{abstract}



\section{Introduction}
In 1985, Effros and Haagerup studied local reflexivity for \(C^*\)-algebras \cite{eh}. In his 1994 ICM address, Kirchberg recorded that every exact \(C^*\)-algebra is locally reflexive and asked whether the converse holds \cite{kirchberg-icm}. In that address, under the operator approximation property, local reflexivity implies exactness \cite{kirchberg-icm}.

For several classes of \(C^*\)-algebras the converse does hold. For a discrete group \(\Gamma\) with Kirchberg's factorization property, exactness and local reflexivity of the full group \(C^*\)-algebra \(C^*(\Gamma)\) are each equivalent to amenability of \(\Gamma\) (see \cite{kirchberg-nonsemisplit} and \cite{brown}). This applies in particular to residually finite groups. Kirchberg recorded in his Copenhagen lecture that, under Lance's weak expectation property, local reflexivity and exactness are both equivalent to nuclearity \cite{kirchberg}. In 2020, for the uniform Roe algebra \(C_u^*(X)\) of a discrete metric space \(X\) of bounded geometry, Sako characterized both local reflexivity and exactness by property~A of \(X\) \cite{sako-roe}. In 2026, P.~Dong and Z.~Dong proved that local reflexivity and exactness of \(C_r^*(K\wr H)\) are each equivalent to exactness of \(H\) whenever \(K\) is a nontrivial countable exact discrete group and \(H\) is a countable discrete group \cite{dong}.

\begin{samepage}
Kirchberg's general question, posed in his 1994 ICM address~\cite{kirchberg-icm} and recorded again in his Copenhagen lecture~\cite{kirchberg}, is the following:
\begin{quote}
Is every locally reflexive \(C^*\)-algebra exact?
\end{quote}
In question~(a) of his Copenhagen lecture \cite{kirchberg}, Kirchberg calls a finitely presented discrete group \(G\) a Gromov example if its word metric admits no coarse embedding into a Hilbert space. He asks whether \(C_r^*(G)\) fails to be locally reflexive for every such \(G\).

\noindent\textbf{Main Theorem (Theorem~\ref{thm:main}).}
\emph{There exists a finitely presented discrete group \(\Gamma\) whose word metric admits no coarse embedding into a Hilbert space and for which \(C_r^*(\Gamma)\) is locally reflexive and nonexact.}\par
\end{samepage}

Thus \(C_r^*(\Gamma)\) gives a negative answer to both Kirchberg's general question and his special question about Gromov examples.

A \(C^*\)-algebra \(A\) is \emph{exact} if for every \(C^*\)-algebra \(B\) and every closed two-sided ideal \(J\subseteq B\), the sequence
\[
 0\longrightarrow A\minT J
 \xrightarrow{\mathrm{id}_A\otimes\iota} A\minT B
 \xrightarrow{\mathrm{id}_A\otimes q} A\minT (B/J)
 \longrightarrow 0
\]
is exact, where \(\iota:J\hookrightarrow B\) is the inclusion and \(q:B\to B/J\) is the quotient map. Following Effros and Haagerup \cite{eh}, \(A\) is \emph{locally reflexive} if for every finite-dimensional operator space \(E\subset A^{**}\), the inclusion \(E\hookrightarrow A^{**}\) is a pointwise weak\(^*\) limit of completely contractive maps into \(A\).

In Section~\ref{sec:group} we construct \(G_0\) and prove that \(C_r^*(G_0)\) is nonexact and that \(G_0\) admits no finite presentation. In Section~\ref{sec:layers} we separate the relator graphs into layers and construct compatible retractions. In Section~\ref{sec:lifts} we prove uniform property~A for sparse supports. In Section~\ref{sec:failure} we show that if the bidual tensor norm bound fails, then there are vectors with positive mass on such supports. In Section~\ref{sec:bidual} we use these supports to prove the bound and conclude local reflexivity. In Section~\ref{sec:finite} we embed \(G_0\) in a finitely presented group \(\Gamma\) by a construction that preserves local reflexivity of the reduced group algebra.

\section{Construction of \texorpdfstring{\(G_0\)}{G0} and nonexactness}\label{sec:group}
\subsection{Expanders with an edge bound on small sets}
All graphs are undirected, and path length counts edges. The symbol \(E_\Theta(S)\) denotes the set of edges with both endpoints in \(S\), and \(\partial_E S\) denotes the set of edges with one endpoint in \(S\) and one endpoint outside \(S\).

\begin{lem}\label{lem:graphs}
There is a recursive sequence of finite connected simple graphs \(\Theta_n\) with \(N_n=|V(\Theta_n)|\to\infty\). Their girths are denoted by \(h_n\). The vertex degrees lie between \(5\) and \(6\). For some constants \(c,C,\varepsilon>0\), we have
\[
 h_n\ge c\log N_n,\qquad \diam\Theta_n\le C\log N_n,
\]
and \(|\partial_E S|\ge\varepsilon|S|\) whenever \(n\ge1\) and \(S\subseteq V(\Theta_n)\) satisfies \(0<|S|\le N_n/2\).
Moreover, for each \(\alpha>0\) there exist \(\gamma>0,n_0\) such that
\begin{equation}\label{eq:sparse}
 |E_{\Theta_n}(S)|\le(1+\alpha)|S|
 \qquad(n\ge n_0,\quad |S|\le\gamma N_n).
\end{equation}
\end{lem}
\begin{proof}
In the six-regular configuration model on \(N\) vertices \cite{bordenave}, it suffices to treat \(\alpha=1/i\) for positive integers \(i\). For a fixed set of \(k\) vertices with \(1\le k\le N/16\) and \(m=\lceil(1+1/i)k\rceil\), there are at most \((6k)^{2m}/(2^m m!)\) ways to prescribe \(m\) disjoint pairs among the incident half-edges. Since \(m\le2k\), each prescription has probability at most \((4N)^{-m}\). Using \(m!\ge(m/e)^m\) and \(\binom Nk\le(eN/k)^k\), the probability that some such set spans at least \(m\) edges is bounded by
\[
 (eN/k)^k(16k/N)^m\le [1024(k/N)^{1/i}]^k .
\]
We choose \(\gamma_i=(4\cdot1024)^{-i}\). For \(k\le\gamma_iN\) we have \(1024(k/N)^{1/i}\le1/4\), so the probability is at most \(4^{-k}\). For fixed \(i\) and \(k\le\sqrt N\), the base in the displayed bound is at most \(1024N^{-1/(2i)}\), so the sum over these \(k\) is \(o(1)\). The remaining terms up to \(\gamma_iN\) sum to at most \(\sum_{k>\sqrt N}4^{-k}=o(1)\). For fixed degree the probability of simplicity is bounded away from zero, and the conditional law is uniform on simple six-regular graphs \cite{bordenave}. By Friedman's second eigenvalue theorem \cite{bordenave}, the second adjacency eigenvalue is at most \(5\) with probability tending to one, since \(2\sqrt5<5\).

The exploration radius is \(g=\lfloor\log_5(N)/10\rfloor\). The ball of radius \(g\) about one vertex is explored, including edges between boundary vertices. The exploration exposes at most \(O(5^{g+1})\) pairs of half-edges. At each step the conditional probability of encountering a previously discovered vertex is \(O(5^{g+1}/N)\). For a fixed root, a union bound over pairs of exploration steps bounds the probability of at least two collisions by \(O(5^{4(g+1)}/N^2)\). The probability that this occurs at any of the \(N\) roots is therefore
\[
 O\bigl(5^{4(g+1)}/N\bigr)=o(1).
\]
If distinct simple cycles of length at most \(g\) share a vertex, an exploration from that vertex incurs at least two collisions. The random variable \(S_N\) counts the vertices on cycles of length at most \(g\). An exploration from each such vertex incurs at least one collision, so \(\mathbb E S_N=O(5^{2(g+1)})=O(N^{1/5})\). By Markov's inequality,
\[
 \Pr(S_N>N^{1/2})=O(N^{-3/10}).
\]
The probabilities of the exceptional events still tend to zero after conditioning on simplicity, whose probability is bounded away from zero. Thus, for any fixed finite list of small-set bounds, there exists a simple graph satisfying all of them and the expansion bound, with vertex-disjoint short cycles containing at most \(N^{1/2}\) vertices in total.

One edge is deleted from each short cycle. The deleted edges form a matching. The resulting graph has minimum degree five and girth greater than \(g\), and deletion preserves the upper bounds on the number of edges inside small sets. For \(|S|\le\gamma_2N\), the new edge boundary has size at least
\[
 5|S|-2|E(S)|\ge2|S|.
\]
The spectral gap of at least one gives the original graphs edge expansion at least \(1/2\). At most \(N^{1/2}\) edges were deleted, so for \(\gamma_2N\le |S|\le N/2\) the new edge boundary satisfies
\[
 |\partial_E S|\ge |S|/2-N^{1/2}
 \ge \left(\tfrac12-\frac{1}{\gamma_2\sqrt N}\right)|S|.
\]
For all sufficiently large \(N\), the coefficient is at least \(1/4\). The two bounds together imply uniform edge expansion and hence connectedness. For any vertex \(v\), \(B_r\) denotes \(B(v,r)\). Since the maximum degree is six, \(|B_{r+1}\setminus B_r|\ge|\partial_E B_r|/6\). Thus the balls grow by a fixed factor until they contain more than half the vertices. Two such balls intersect, and the diameter is \(O(\log N)\).

Let \(N_0=h_0=0\). At stage \(n\), finite simple connected graphs are enumerated in increasing order of size and, within each size, lexicographically by adjacency matrix. Let \(\Theta_n\) be the first graph in this order with \(N>N_{n-1}\), degrees between five and six, edge expansion at least \(1/4\), girth \(h\) satisfying \(5^{10h}>N\) and \(\lfloor h/24\rfloor>\max(1,\lfloor h_{n-1}/24\rfloor)\), and the small-set bounds above for \(1\le i\le\max(n,2)\). These are finite tests. The preceding estimates give qualifying graphs for arbitrarily large \(N\) at each stage, so the search terminates. Given \(\alpha>0\), we choose \(1/i\le\alpha\). Then \(\gamma_i\) works in \eqref{eq:sparse} for every \(n\ge i\).
\end{proof}

\subsection{Colored graphical labeling}
Each oriented edge is labeled by a letter, and the reverse edge is labeled by its inverse. The graphical presentation has these letters as generators and the words read on all closed paths as relators. In Lemma~\ref{lem:graphs}, the integers \(\lfloor h_n/24\rfloor\) are strictly increasing and all exceed one. By Osajda's labeling theorem and its recursive construction \cite[Theorem~2.7 and Remark~2.8]{osajda}, we may recursively choose a reduced labeling over a finite alphabet such that the label of a simple path of length at least \(h_n/24\) in any relator graph occurs nowhere else. Here we use \(\sup_n\bigl(\diam(\Theta_n)/h_n\bigr)<\infty\). Adding a color coordinate preserves this strong \(C'(1/24)\) condition. By the convex embedding lemma of Gruber and Sisto \cite{gruber-sisto}, each relator graph embeds isometrically with convex image in the Cayley graph of the initial presentation and in that of the refined presentation below. Every geodesic between two vertices of the embedded graph lies in its image.

We use the right-invariant word metric \(d(x,y)=|yx^{-1}|\), in which each oriented edge has the form \(x\mapsto sx\). A vertex with coordinate \(u\) in the usual right Cayley graph has coordinate \(x=u^{-1}\) here. The element acting by left multiplication for a presentation letter \(t\) is \(s=t^{-1}\). Thus the element acting along a path labeled \(t_1\cdots t_d\) is \(t_d^{-1}\cdots t_1^{-1}\). We use this order in every truncation. All placements of the same relator graph are right translates of one another.

\begin{lem}\label{lem:energy}
There is a coloring of the unoriented edges of all the relator graphs with a common finite palette such that the following estimate holds. Let \(\G\) be the group of the refined graphical presentation in which an oriented edge with label \(t\) and color \(c\) has label \((t,c)\), with inverse \((t^{-1},c)\). For every copy \(C\) of a relator graph in its Cayley graph, with \(N_C=|V(C)|\), we have
\begin{equation}\label{eq:energy}
 \mathcal E(C):=\bigl|\{(x,y,z,w)\in V(C)^4:xy^{-1}=zw^{-1}\}\bigr|\le4N_C^2.
\end{equation}
\end{lem}
\begin{proof}
The count is made in one relator graph, with vertices in the coordinates of the initial group. Starting from \((y,w)\) with \(y\ne w\), pairs of oriented edges with the same original label are followed. The element is \(u=y^{-1}w\). Simultaneous left multiplication preserves \(a^{-1}b=u\), so every reachable pair is \((a,au)\) and both coordinate projections are injective. A matched pair uses distinct unoriented edges. Indeed, matching an edge to itself in the same orientation would force \(a=au\), and matching it in reverse would equate a letter with its formal inverse.

The unoriented edges are colored independently and uniformly with \(q\) colors. A paired edge is retained when its two colors agree, and \(c(y,w)\) is the size of the component of \((y,w)\) in the retained graph. If \(c(y,w)>m\), this component contains a tree \(T\) with \(m\) edges rooted at \((y,w)\). A traversal of \(T\) using each edge twice determines \(T\). At each step there are at most six choices in the first coordinate and, by the reduced labeling \cite{osajda}, at most one match in the second. Thus there are at most \(6^{2m}\) candidate trees.

For a fixed candidate \(T\), a directed graph \(\Gamma\) is formed on the unoriented edges used by \(T\), with an arrow \(e\to e'\) for each tree edge projecting to \(e\) and \(e'\) in the first and second coordinates. Here \(v=|V(\Gamma)|\), and \(r\) is the number of connected components after forgetting orientations. Injectivity of the first projection implies \(d^+(e)\le1\). Each component has at least two vertices, since every vertex is incident to an arrow and \(e\ne e'\). Exactly \(q^r\) of the \(q^v\) colorings are constant on each component. Hence
\[
 m=\sum_{e\in V(\Gamma)}d^+(e)\le v,\qquad
 2r\le v,\qquad
 q^{r-v}\le q^{-m/2}.
\]
With \(q=(4\cdot6^2)^2\), the union bound is
\begin{gather*}
 \Pr(c(y,w)>m)\le 6^{2m}q^{-m/2}=4^{-m},\\
 \mathbb E\,c(y,w)=\sum_{m\ge0}\Pr(c(y,w)>m)
                 \le\sum_{m\ge0}4^{-m}=\frac43 .
\end{gather*}
By linearity of expectation, each graph admits a coloring for which
\[
 \sum_{y\ne w}c(y,w)\le\tfrac43 N_C(N_C-1).
\]
On each graph we choose the first coloring in lexicographic order satisfying this inequality. Each \(c(y,w)\) is computed by traversing the finite graph of ordered distinct vertex pairs along edges with matching labels and colors. Thus the coloring is recursive. The refined letters that occur generate \(\G\).

The homomorphism \(\pi\) from the refined group to the initial group forgets colors. Each refined relator maps to the corresponding original relator, and \(\pi\) is injective on \(C\) by the embedding of the relator graph in the initial group \cite{gruber-sisto}. We identify \(\pi(C)\) with that graph by right translation. Here \(n_C(s)=|\{(x,y)\in C^2:x=sy\}|\). The count in the refined group is
\[
 \mathcal E(C)=\sum_{s\in G_0}n_C(s)^2
 =N_C^2+\sum_{\substack{y,w\in C\\y\ne w}}
         |\{x\in C:xy^{-1}w\in C\}|.
\]
The summand \(N_C^2\) is the contribution of the pairs with \(y=w\), and each such pair forces \(x=z\). For \(y\ne w\) and \(z=xy^{-1}w\in C\), right translation by \(y^{-1}w\) carries a geodesic from \(y\) to \(x\) in \(C\) to a geodesic from \(w\) to \(z\) with the same refined labels. Convexity of that embedded copy keeps this geodesic in \(C\). Under \(\pi\), the images of the two paths form a retained path from \((\pi(y),\pi(w))\) to \((\pi(x),\pi(z))\). Distinct choices of \(x\) have distinct first coordinates, so
\[
 \bigl|\{x\in C:xy^{-1}w\in C\}\bigr|\le c(\pi(y),\pi(w)).
\]
Therefore
\[
 \mathcal E(C)\le N_C^2+\tfrac43 N_C(N_C-1)<4N_C^2,
\]
as required. Simultaneous right translation of the four coordinates preserves both group differences.
\end{proof}

\subsection{Nonexactness and failure of finite presentability}
Let \(\Sigma\) consist of one representative of each inverse pair of oriented refined letters that occur. For an oriented path \(\gamma\), its label \(w(\gamma)\) is a word in the free group \(F(\Sigma)\). The resulting presentation is
\[
 G_0=\langle\,\Sigma\mid w(\gamma)=1,\quad
       \gamma\text{ a closed path in some }\Theta_n\,\rangle .
\]
\begin{prop}\label{prop:nonexact}
The group \(G_0\) with its word metric admits no coarse embedding into a Hilbert space, and \(C_r^*(G_0)\) is nonexact.
\end{prop}
\begin{proof}
The graphs \(\Theta_n\) form a bounded-degree expander family by Lemma~\ref{lem:graphs}. Since the refined labeling satisfies graphical \(C'(1/24)\), each \(\Theta_n\) embeds isometrically in the Cayley graph of \(G_0\) \cite{gruber-sisto}. A coarse embedding of \(G_0\) into Hilbert space would restrict to maps on all the \(\Theta_n\) with common coarse control functions, which the expander obstruction rules out \cite[Corollary~3.3]{osajda}. By Ozawa's theorem \cite{ozawa}, exactness of the reduced algebra of a finitely generated group implies coarse embeddability of the group into Hilbert space. Hence \(C_r^*(G_0)\) is nonexact.
\end{proof}

For \(T\ge0\), \(K_T\) is the normal closure in \(F(\Sigma)\) of the closed-path words from relator graphs of girth at most \(T\). The union \(K=\bigcup_T K_T\) is the normal closure of all the relators, since each consequence involves only finitely many conjugates of relators and their inverses. The inclusion \(K_T\subseteq K\) induces the canonical quotient map \(q_T:H_T\twoheadrightarrow G_0\), where \(H_T=F(\Sigma)/K_T\) and \(G_0=F(\Sigma)/K\).

\begin{prop}\label{prop:fp}
For every \(T\ge0\), the group \(H_T\) is finitely presented and hyperbolic. The group \(G_0\) admits no finite presentation.
\end{prop}
\begin{proof}
Each \(H_T\) is finitely presented. Only finitely many relator graphs are retained, and a spanning tree in each determines finitely many fundamental cycles. By Gruber's theorem for finite graphical small cancellation presentations \cite{gruber}, \(H_T\) is hyperbolic, with the unused letters contributing a free factor of finite rank. 

Finite presentability would force this increasing sequence of normal subgroups to reach \(K\) at a finite stage. Indeed, if \(G_0\) were finitely presented, \(K\) would have a finite family of normal generators in \(F(\Sigma)\), all of which would lie in a common \(K_T\). For that \(T\) we would have \(K_T=K\) and hence \(H_T=G_0\). Hyperbolic groups have property~A \cite{tu} and are exact \cite{ozhyp}, contradicting Proposition~\ref{prop:nonexact}.
\end{proof}

\section{Layers and retractions}\label{sec:layers}
The family \(\Cc\) consists of all placements of the relator graphs in the Cayley graph, with coincident images counted once. We use \(C\) for a placement and its vertex set, and \(h_C\) for its girth. Every Cayley edge between two adjacent vertices of \(C\) is a geodesic and hence belongs to \(C\) by convexity. Since \(C\) is simple and every letter occurs in a relator graph, an ordered pair of adjacent vertices determines its letter uniquely. The intersection graph has vertex set \(\Cc\), with an edge between distinct placements that meet. Every Cayley edge belongs to a placement, so the intersection graph is connected. Relative to a base placement \(O\in\Cc\), layer \(t\) consists of the placements at distance \(t\) from \(O\) in the intersection graph. The subgraph \(U_t\) is the union, including edges, of all placements in layers \(0,\ldots,t\).

The maps \(f_C\) constructed in Section~\ref{sec:lifts} must agree at every vertex \(x\) shared by two placements in the same layer. We show that both placements contain the same oriented path to \(x\) from a vertex in a preceding layer.

\begin{lem}\label{lem:gates}
For a placement \(C\) in layer \(t>0\), its intersection with the preceding layers is \(I_C=C\cap U_{t-1}\), and \(m_C=\lfloor h_C/24\rfloor\). For \(x\in C\), \(l_C(x)\) denotes \(d_C(x,I_C)\), and \(T_C=\{x\in C:l_C(x)\le4m_C\}\).
\begin{enumerate}
\item[\rm(i)] There is a vertex \(r_C\in I_C\) for which \(I_C\) is a connected subtree of \(B_C(r_C,m_C)\). Every edge of \(C\) with both endpoints in \(I_C\) already lies in an earlier layer, and \(T_C\) induces a tree. Every \(x\in T_C\) has a unique nearest vertex in \(I_C\), denoted by \(p_C(x)\).
\item[\rm(ii)] If \(C\) and \(D\) are distinct placements in the same layer and \(x\in C\cap D\), then \(x\in T_C\cap T_D\), and we have
\[
 p_C(x)=p_D(x),\qquad l_C(x)=l_D(x)\le\min\{m_C,m_D\},
\]
and the paths in the trees \(T_C\) and \(T_D\) from this common vertex to \(x\) coincide as oriented edge paths.
\end{enumerate}
\end{lem}
\begin{proof}
A finite family of placements is lifted to a single truncation, keeping the prescribed intersections and their layers. The initial family consists of either \(C\) and finitely many of its earlier neighbors, or two intersecting placements in the same layer. A shortest chain from \(O\) is adjoined to each of these placements, and the resulting family is \(\mathcal P\). For each \(D\in\mathcal P\), a word \(b_D\) represents its basepoint, and for each \(x\in D\), a path from that basepoint to \(x\) in \(D\) has left multiplication word \(u_{D,x}\). Each vertex \(x\in\bigcup_{D\in\mathcal P}D\) has a representative word \(a_x\) common to all placements containing it. The words \(u_{D,x}b_Da_x^{-1}\) lie in \(K\). Since the subgroups \(K_T\) are increasing and \(K=\bigcup_T K_T\), a single \(K_T\) contains all these finitely many words. The index \(T\) is increased if necessary to retain the relator graph of each \(D\in\mathcal P\) and an occurrence of every letter. For the placement \(\widetilde D\) based at \(b_DK_T\), we have
\[
 (u_{D,x}b_D)K_T=a_xK_T=(u_{D',x}b_{D'})K_T
 \qquad(D,D'\in\mathcal P,\ x\in D\cap D').
\]
Distinct vertices have distinct lifts since \(q_T(a_xK_T)=x\).

The two intersection graphs are \(\mathcal G\) for all placements in \(G_0\) and \(\mathcal G_T\) for placements of the retained graphs in \(H_T\). Projecting any chain from \(\widetilde O\) to \(\widetilde D\) and deleting consecutive repetitions leaves a chain from \(O\) to \(D\) of no greater length. Conversely, each of the prescribed shortest chains from \(O\) lifts with all its intersections and has the same length in \(H_T\). This also holds for its initial segments, so
\[
 d_{\mathcal G_T}(\widetilde O,\widetilde D)=d_{\mathcal G}(O,D)
 \qquad(D\in\mathcal P).
\]

Each distinct placement of a retained graph in \(H_T\) is coned off. Every base edge lies in a cone. The complex is simply connected because every relator contracts in its cone and a path through a cone vertex can be replaced, relative to its endpoints, by a path in its base. The retained graphs still satisfy \(C'(1/24)\). A piece shared by two distinct cone bases has two distinct occurrences in the labeled graphs, since an occurrence and its initial group vertex determine the placement. If a reduced piece in a base of girth \(h\) had length at least \(h/24\), its initial segment of length \(\lceil h/24\rceil<h\) would be simple. Its two occurrences would contradict the labeling condition in Section~\ref{sec:group}. Thus each reduced piece has length less than \(h/24\). Every nontrivial reduced cycle in the base has length at least \(h\), so it cannot be a concatenation of fewer than seven pieces. The complex therefore satisfies \(C(7)\) \cite{gruber}.

The nerve \(W\) of these cones is systolic by \cite{op}. It is finite dimensional since at any base vertex the number of placements is at most the sum of the vertex counts of the retained graphs. Its \(1\)-skeleton is \(\mathcal G_T\). By \cite{js}, the projection of a simplex \(\sigma\) in the sphere of radius \(t>0\) about \(\widetilde O\) onto the preceding ball is the nonempty simplex
\[
 \operatorname{Res}(\sigma,W)\cap B_{t-1}(\widetilde O,W),
\]
where the residue is the subcomplex generated by the simplices containing \(\sigma\).

For \(\sigma=\{\widetilde C\}\), the vertices of the projection are the neighbors of \(\widetilde C\) in layer \(t-1\) of \(\mathcal G_T\). For the prescribed earlier neighbors \(D_1,\ldots,D_k\) of \(C\), the simultaneous lift preserves all intersections \(C\cap D_i\). The distance equality for \(D_i\in\mathcal P\) places each \(\widetilde D_i\) in layer \(t-1\). Thus all \(\widetilde D_i\) lie in the projection simplex. By flagness of a systolic complex \cite{js}, they span a simplex with \(\widetilde C\). The corresponding cones share a base vertex, whose image lies in \(C\cap D_1\cap\cdots\cap D_k\).

For a same-layer edge \(\sigma=\{\widetilde C,\widetilde D\}\), the projection contains a vertex \(\widetilde E\). This vertex spans a simplex with the edge, so the three cones share a base vertex. Its image belongs to \(C\cap D\cap E\), where \(E=q_T(\widetilde E)\). Since \(E\) meets \(C\) and projection does not increase chain length,
\[
 t-1=d_{\mathcal G}(O,C)-1
 \le d_{\mathcal G}(O,E)
 \le d_{\mathcal G_T}(\widetilde O,\widetilde E)=t-1 .
\]
Thus \(E\) is in layer \(t-1\), and \(C\cap D\cap U_{t-1}\ne\varnothing\).

The sets \(C\cap D\), as \(D\) ranges over the earlier neighbors of \(C\), have the finite intersection property by the preceding argument. Since \(C\) is finite, one vertex \(r_C\in C\) lies in every earlier neighbor. The radius below is \(m=m_C\). Each \(y\in I_C\) lies with \(r_C\) in some earlier neighbor. By convexity \cite{gruber-sisto}, a geodesic between them lies in both placements. A positive-length shared geodesic has two distinct occurrences, since an occurrence and its starting vertex determine a placement. The labeling therefore limits its length by \(m\). Thus the earlier edges connect \(I_C\) inside \(B_C(r_C,m)\). The induced ball \(B_C(r_C,5m)\) is a tree, since an extra edge in a breadth-first tree would form a cycle of length at most \(10m+1<h_C\). Hence every \(C\)-edge with both endpoints in \(I_C\) is already among those earlier edges. The \(4m\)-neighborhood \(T_C=\{y\in C:l_C(y)\le4m\}\) of \(I_C\) is connected and lies in \(B_C(r_C,5m)\), so it too induces a tree. For any \(x\in T_C\), a shortest path from \(x\) to \(I_C\) stays in \(T_C\), since at every vertex its remaining length bounds the distance to \(I_C\). In this tree the paths from \(x\) to the connected subtree \(I_C\) first enter it at the same vertex. This vertex is the unique nearest point \(p_C(x)\). This proves {\rm(i)}.

For \(x\in C\cap D\) with \(C,D\) distinct in layer \(t\), the preceding argument ensures that \(C\cap D\cap U_{t-1}\) contains a vertex \(v\). By the same convexity, a geodesic \((x_0,\ldots,x_k)\) from \(x_0=x\) to \(x_k=v\) lies in \(C\cap D\). The same labeling bound implies \(k\le\min\{m_C,m_D\}\). This geodesic first meets \(U_{t-1}\) at a vertex \(x_i\). The geodesic lies in both tree neighborhoods since each vertex is within \(k\) steps of \(v\) along it. In each tree the first vertex of the path that lies in \(U_{t-1}\) is \(x_i\). By~{\rm(i)},
\[
 p_C(x)=p_D(x)=x_i,\qquad l_C(x)=l_D(x)=i\le\min\{m_C,m_D\}.
\]
By uniqueness of the path in each tree, both oriented paths from \(x_i\) to \(x\) are the reverse of the same segment \((x_0,\ldots,x_i)\). This proves {\rm(ii)}.
\end{proof}

\begin{lem}\label{lem:ret}
For \(t\ge1\) there is a random simplicial retraction \(P:U_t\to U_{t-1}\) under which each edge first appearing in layer \(t\) collapses to a vertex with probability at least \(1/2\). The intrinsic graph metric on \(U_t\) agrees with the group metric.
\end{lem}
\begin{proof}
On a placement \(C\) of layer \(t\), the subscripts are omitted. The threshold \(J\) is uniformly distributed on \(\{m,\ldots,3m-1\}\). For \(l(x)\le4m\), \(P_C(x)\) is the point of \(I\) at distance
\[
 \min\bigl\{d_C(p(x),r),\, (l(x)-J)_+\bigr\}
\]
from \(p(x)\) toward \(r\), where \(a_+=\max\{a,0\}\). Every vertex with \(l>4m\) is sent to \(r\). This fixes \(I\) and agrees with \(p\) on \(l\le m\). Both endpoints of a new edge in the tree have the same nearest vertex \(p\) and depths \(l,l+1\). Their images are distinct only if
\[
 0\le l-J<d_C(p,r).
\]
Since \(d_C(p,r)\le m\), at most \(m\) of the \(2m\) choices of \(J\) send the two endpoints to distinct images. At depth \(4m\) the image is already \(r\), so edges leaving the tree neighborhood also collapse. Every edge thus maps to a vertex or to an edge of \(U_{t-1}\).

The thresholds for distinct placements in the layer are independent. By Lemma~\ref{lem:gates}, the local maps agree on overlaps and therefore extend to a single map \(P:U_t\to U_{t-1}\). It fixes \(U_{t-1}\) pointwise and satisfies \(d_{U_{t-1}}(Px,Py)\le1\) on every edge \(\{x,y\}\) of \(U_t\), as required for a simplicial retraction. Every group geodesic between two vertices of \(U_t\) has finitely many edges. All of them lie in some \(U_{t'}\) with \(t'\ge t\). Retracting the path to \(U_t\) preserves its endpoints and does not increase its length. The inclusion of \(U_t\) into the Cayley graph is \(1\)-Lipschitz, and this is the reverse inequality.
\end{proof}

Each vertex belongs to a designated placement in the layer where it first appears. This assignment is deterministic. The resulting partition is \((V_C)_{C\in\Cc}\). For \(C\ne O\), \(C^\circ=\{x:l_C(x)>h_C/4\}\). By Lemma~\ref{lem:gates}, for every nonroot placement we have
\[
 C\setminus V_C\subset\{l_C\le m_C\},\qquad C^\circ\subset V_C .
\]
For every \(Q>h_O\), the sets \(C^\circ\) in distinct graphs with \(h_C>Q\) are at pairwise group distance greater than \(5Q/24\). Indeed, a path joining two points of such sets \(C^\circ\) is retracted into \(U_t\) for the higher of their two layers. Starting at the higher endpoint \(x\in C^\circ\), the retracted path remains in \(C\) until its depth satisfies \(l_C\le m_C\). If the other endpoint lies in \(C\) and belongs to an earlier layer, it already lies in \(I_C\). In either case the segment in \(C\) has length greater than \(h_C/4-m_C\). Moreover, the upper degree bound of six and the tree growth up to half the girth at minimum degree five imply, for an absolute constant \(c_0\),
\begin{equation}\label{eq:shallow}
 e_Q:=\sup_{\substack{C\in\Cc\\ h_C>Q}}\frac{|C\setminus C^\circ|}{N_C}
 \le c_0\sup_{\substack{C\in\Cc\\ h_C>Q}}\frac{5^{7h_C/24}}{4^{h_C/2}}
 \longrightarrow 0 \qquad(Q\to\infty).
\end{equation}
The set in the numerator lies in \(B_C(r_C,m_C+h_C/4)\). Counting nonbacktracking paths of depth \(\lfloor(h_C-1)/2\rfloor\) bounds the denominator from below.

\section{Uniform property A for sparse sets}\label{sec:lifts}
We prove that a sequence of finite sets has uniform property~A if its neighborhoods satisfy the sparsity condition \eqref{eq:support} for every fixed radius.
All neighborhoods refer to the metric on \(G_0\), so \(\Nbh_L(Y)=\{x\in G_0:d(x,Y)\le L\}\) and \(B_L=B_d(e,L)\). A sequence of finite sets \(Y_j\subset G_0\) has \emph{uniform property A} if for every \(R\ge1,\eta>0\) there are a common radius \(S<\infty\) and probability measures \(\mu_{j,x}\) on \(G_0\), indexed by \(x\in Y_j\), such that
\begin{equation}\label{eq:pa}
 \supp\mu_{j,x}\subset B_d(x,S),\qquad
 \|\mu_{j,x}-\mu_{j,y}\|_1\le\eta\quad(x,y\in Y_j,\ d(x,y)\le R).
\end{equation}
These measures may have support outside \(Y_j\). For each row \(j\), integer \(L\ge0\), and girth threshold \(T\), the density is
\[
 \Delta_{j,L}(T)
   :=\sup_{\substack{C\in\Cc\\ h_C>T}}
       \frac{|C\cap\Nbh_L(Y_j)|}{N_C}.
\]
The sparsity condition is
\begin{equation}\label{eq:support}
 \lim_{T\to\infty}\left(\limsup_{j\to\infty}\Delta_{j,L}(T)\right)=0
 \qquad\text{for each fixed }L .
\end{equation}
Thus for every \(L\) and \(\epsilon>0\) there is a threshold \(T_0\) and, for this threshold, an index \(j_0\) such that \(\Delta_{j,L}(T)<\epsilon\) for all \(j\ge j_0\) and \(T\ge T_0\). The same \(j_0\) works for these larger \(T\) because \(\Delta_{j,L}\) is nonincreasing.
We obtain the measures in \eqref{eq:pa} by averaging over random sections of a single quotient \(q_M:H_M\to G_0\) with hyperbolic \(H_M\), using the right-invariant word metric on both groups. A section \(f\) reads an edge \(x\to sx\) correctly if \(f(sx)=sf(x)\), where \(s\) denotes the same oriented letter in both groups. For \(Q\ge h_O\), \(D_Q\) is the maximum diameter of the finitely many relator graphs of girth at most \(Q\).

In the next lemma, local sections are glued with an error bound independent of the layer. In Proposition~\ref{prop:lift}, sparsity and random forests produce the required local sections in a common truncation for all sufficiently large rows.
\begin{lem}[Gluing along the layers]\label{lem:layer-gluing}
Let \(Y\subset G_0\) be finite, and let \(R\ge1\), \(0<\delta<1/4\), and \(M\ge Q\ge h_O\). Suppose that \(1/(2m_C)\le\delta\) whenever \(h_C>Q\). Let \(k\ge1\) be an integer with \(2^{-k}\le\delta\), and let \(Z=\Nbh_{R+kD_Q}(Y)\). Suppose that for each placement \(C\) there is a random section \(\sigma_C:C\to H_M\) of \(q_M\) over \(C\) with the following properties.
\begin{itemize}
\item If \(h_C\le Q\), the section is deterministic and reads every edge of \(C\) correctly.
\item If \(h_C>Q\), the section reads each fixed edge of \(C[Z\cap C]\) incorrectly with probability at most \(\delta\).
\end{itemize}
Under these hypotheses there is a random section \(f:G_0\to H_M\) of \(q_M\) such that
\[
 \Pr\bigl(f(sx)\ne sf(x)\bigr)\le 2\delta
 \qquad\text{whenever }x,sx\in\Nbh_R(Y).
\]
\end{lem}
\begin{proof}
All layers, the intersections \(I_C\), and the nearest points \(p_C\) are computed in \(G_0\). Each edge is assigned a placement containing it in its first layer. The local sections are sampled independently over the placements. In each nonroot placement the threshold is independent of all local sections and of the thresholds in the other placements. The random variables through layer \(t\) generate the \(\sigma\)-algebra \(\mathcal F_t\). The induction starts with \(f_0=\sigma_O\) on \(U_0=O\). At layer \(t\ge1\), the section \(f_{t-1}:U_{t-1}\to H_M\) extends as follows.

If \(h_C\le Q\), the random retraction \(P_C\) from Lemma~\ref{lem:ret} determines
\begin{equation}\label{eq:smallchart}
 f_C(x)=\sigma_C(x)\sigma_C(P_Cx)^{-1}f_{t-1}(P_Cx).
\end{equation}
If \(h_C>Q\), \(J_C\) is uniformly distributed on \(\{m_C,\ldots,3m_C-1\}\). For \(l_C(x)\le J_C\), we have
\[
 f_C(x)=w_{p_C(x),x}f_{t-1}(p_C(x)),
\]
where \(w_{p_C(x),x}\in H_M\) acts by left multiplication along the tree path from \(p_C(x)\) to \(x\). For \(l_C(x)>J_C\), \(f_C(x)=\sigma_C(x)\). In all these cases \(q_M(f_C(x))=x\), and \(f_C\) agrees with \(f_{t-1}\) on \(I_C\).

On an overlap the two formulas agree. For \(x\) in two distinct placements \(C,D\) of the same layer, these placements determine, by Lemma~\ref{lem:gates}, the same vertex \(z=p_C(x)=p_D(x)\) of \(U_{t-1}\) and the same oriented path from \(z\) to \(x\). Its length is at most \(\min(m_C,m_D)\). In a placement of girth at most \(Q\), the retraction sends \(x\) to \(z\) and \(\sigma_C(x)\sigma_C(z)^{-1}=w_{z,x}\) is independent of the basepoint lift. In a placement of larger girth, this length is at most every admissible threshold. Hence for every outcome \(\omega\), we have
\[
 f_C(x;\omega)=w_{z,x}f_{t-1}(z;\omega)=f_D(x;\omega).
\]
Thus the maps \(f_C\) agree on every overlap, including vertices shared by infinitely many placements. Their common extension \(f_t:U_t\to H_M\) satisfies \(f_t|_{U_{t-1}}=f_{t-1}\). Computation of each value in a placement fixed in advance in its first layer implies \(\mathcal F_t\)-measurability on \(U_t\) by induction. Since \(\bigcup_t U_t=G_0\), there is a unique section \(f\) with \(f|_{U_t}=f_t\) for all \(t\).

For an edge \(e=(x,sx)\) first appearing in layer \(t\), its designated placement is \(C\), and \(A_e=\{f(sx)\ne sf(x)\}\). Root edges are read correctly. A new edge has an endpoint outside \(I_C\), since, by Lemma~\ref{lem:gates}, every edge with both endpoints in \(I_C\) already lies in an earlier layer. In the case \(h_C>Q\) with both endpoints in \(Z\), the depths are \(a=l_C(x)\) and \(b=l_C(sx)\). If \(\max\{a,b\}\le J_C\), the endpoints have the same nearest point \(p\) in \(I_C\), and one tree path from \(p\) extends the other by \(e\). Hence \(w_{p,sx}=s w_{p,x}\) and \(f\) reads \(e\) correctly. If \(\min\{a,b\}>J_C\), both values are the corresponding values of \(\sigma_C\). It follows that
\[
 A_e\subseteq
 \{\sigma_C(sx)\ne s\sigma_C(x)\}
 \,\cup\,\{\min\{a,b\}\le J_C<\max\{a,b\}\}.
\]
The section hypothesis bounds the first probability by \(\delta\). Since the \(2m_C\) thresholds are equiprobable and \(|a-b|\le1\),
\[
 \Pr(A_e)\le\delta+\frac{|a-b|}{2m_C}\le2\delta .
\]

For \(h_C\le Q\), \(f\) reads \(e\) correctly whenever \(P_C(x)=P_C(sx)\). In the remaining case \(p=P_Cx\) and \(p'=P_C(sx)\) are endpoints of an oriented edge \(e'\) of \(U_{t-1}\). Substituting \(\sigma_C(sx)=s\sigma_C(x)\) into \eqref{eq:smallchart} shows that \(e\) is read correctly exactly when
\[
 f_{t-1}(p')=\sigma_C(p')\sigma_C(p)^{-1}f_{t-1}(p).
\] The multiplier is the oriented letter of \(e'\). The event \(P_Ce=e'\) depends only on the current threshold, while \(A_{e'}\in\mathcal F_{t-1}\). Independence and the collapse probability in Lemma~\ref{lem:ret} therefore imply
\[
 \Pr(A_e)=\sum_{e'}\Pr(P_Ce=e')\,\Pr(A_{e'}),
 \qquad \sum_{e'}\Pr(P_Ce=e')\le\tfrac12 .
\]

The retraction \(P_C\), for a relator graph of girth at most \(Q\), sends the endpoints of \(e\) to an edge in a preceding layer and moves each of them by at most \(D_Q\). For \(0\le n\le k\), \(b_n\) is the supremum of \(\Pr(A_e)\) over edges with both endpoints in \(\Nbh_{R+(k-n)D_Q}(Y)\), with empty supremum zero. For \(n\ge1\), \(P_C\) moves each endpoint by at most \(D_Q\), so the image edge contributes at most \(b_{n-1}\). All these neighborhoods lie in \(Z\), where the estimate for \(h_C>Q\) holds. Thus
\begin{equation}\label{eq:error}
 b_0\le1,\qquad b_n\le\max\{2\delta,b_{n-1}/2\}\quad(1\le n\le k).
\end{equation}
By induction, \(b_n\le\max\{2\delta,2^{-n}\}\), independently of the layer. At \(n=k\) the neighborhood is \(\Nbh_R(Y)\) and \(b_k\le2\delta\), as claimed.
\end{proof}

\begin{prop}\label{prop:lift}
Every sequence of finite sets \(Y_j\subset G_0\) satisfying the sparsity condition \eqref{eq:support} has uniform property~A.
\end{prop}
\begin{proof}
For each integer \(R\ge1\) and tolerance \(\eta>0\), we need a common truncation for all sufficiently large rows. The auxiliary parameters satisfy \(0<\delta<\min\{1/4,\eta/(8R)\}\), \(Q\ge h_O\) with \(1/(2m_C)\le\delta\) for \(h_C>Q\), and \(k\ge1\) an integer with \(2^{-k}\le\delta\). The enlarged radius is \(L=R+kD_Q\), with \(Z_j=\Nbh_L(Y_j)\). For \(\alpha=\delta/4\), the constants \(\gamma,n_0\) are those of \eqref{eq:sparse}. With \(L\) fixed, \eqref{eq:support} ensures that some \(M\ge Q\) satisfies \(\Delta_{j,L}(M)<\gamma\) for every sufficiently large \(j\). Thus \(|Z_j\cap C|\le\gamma N_C\) whenever \(h_C>M\) in those rows. The index \(M\) is increased so that every such graph has index at least \(n_0\) and
\[
 (1+\alpha)\frac{h_C}{h_C-1}\le\frac1{1-\delta}.
\]

In one such row, if \(h_C\le M\), a basepoint of \(C\) is lifted to \(H_M\) and words are read along paths in \(C\). The retained closed-path relations imply path independence, so the resulting section \(\sigma_C:C\to H_M\) reads every edge correctly. For \(h_C>M\) and any edge set \(E'\) of \(C[Z_j\cap C]\), each component of the subgraph with edge set \(E'\) that contains a cycle has \(v\ge h_C\) vertices and, by sparsity, at most \((1+\alpha)v\le(v-1)/(1-\delta)\) edges. A tree component has \(v-1\) edges. These bounds imply
\[
 (1-\delta)|E'|\le\rank(E'),
\]
where \(\rank(E')\) is the size of a maximal forest in \(E'\). By Edmonds' description of the graphic matroid independence polytope \cite{edmonds}, \((1-\delta)\mathbf1\) is a convex combination of forest indicators. A forest is sampled from this combination. Each edge is omitted with probability \(\delta\). For each possible forest, a lift of one root per tree extends along the unique tree paths by their labels. Arbitrary preimages of the remaining vertices of \(C\) complete the section. The resulting random section \(\sigma_C\) reads every retained edge correctly.

By Lemma~\ref{lem:layer-gluing}, there is a random section \(f_j:G_0\to H_M\) whose error probability on each edge in \(\Nbh_R(Y_j)\) is at most \(2\delta\). The fixed group \(H_M\) is hyperbolic by Proposition~\ref{prop:fp}, and its word metric has bounded geometry. By Tu's results on hyperbolic spaces and the \(\ell^1\)-form of property~A \cite{tu}, there exist probability measures \(\nu_u\) on \(H_M\) supported in \(B(u,S)\), with variation at most \(\eta/2\) at distances at most \(R\). The radius \(S\) is common to all these rows. For \(x\in Y_j\), the pushed-forward measures are averaged over the choices of the section:
\[
 \mu_{j,x}=\mathbb E\bigl[(q_M)_*\nu_{f_j(x)}\bigr].
\]
Since \(q_M f_j(x)=x\) and \(q_M\) is distance nonincreasing, \(\mu_{j,x}\) is supported in \(B(x,S)\). For \(x,y\in Y_j\) with \(d(x,y)\le R\), a geodesic \(\gamma\) between them is fixed before sampling \(f_j\). Its vertices lie in \(\Nbh_R(Y_j)\). For each edge \(e\) of \(\gamma\), \(A_e\) denotes the event that \(f_j\) misreads \(e\), and \(E_\gamma=\bigcup_{e\in\gamma} A_e\). On \(E_\gamma^c\) the lifted endpoints are at distance at most \(R\), so the variation is at most \(\eta/2\). On \(E_\gamma\) any two probability measures are at \(\ell^1\)-distance at most two. Thus
\begin{align*}
 \Pr(E_\gamma)&\le\sum_{e\in\gamma}\Pr(A_e)\le2R\delta,\\
 \|\mu_{j,x}-\mu_{j,y}\|_1
 &\le \tfrac{\eta}{2}\Pr(E_\gamma^c)+2\Pr(E_\gamma)
 \le \tfrac{\eta}{2}+4R\delta<\eta .
\end{align*}
The first estimate follows from the union bound, and the second from convexity of the \(\ell^1\)-norm and contractivity of the pushforward \((q_M)_*\) on \(\ell^1\). On each of the finitely many exceptional nonempty rows a single point mass at a vertex of \(Y_j\) is used, and \(S\) is increased to cover the row.
\end{proof}

\section{Sparse supports of positive mass}\label{sec:failure}
For \(g\in G_0\), let \(\lambda_g\) denote the left regular unitary associated with \(g\), and let \(\tau\) denote the canonical trace on the group von Neumann algebra \(L(G_0)=\lambda(G_0)''\). The normal extension of the regular representation is the quotient map
\begin{equation}\label{eq:lambda}
 \lambda^{**}:C_r^*(G_0)^{**}\twoheadrightarrow L(G_0).
\end{equation}
Estimates written for \(C_r^*(G_0)^{**}\) concern the full bidual. An estimate that factors through \(\lambda^{**}\) concerns only the image in \(L(G_0)\).

For any unital \(C^*\)-algebra \(B\) and any nondegenerate representation \(\Pi:C_r^*(G_0)\minT B\to\mathcal B(\mathcal H_\Pi)\), the representations \(\pi(a)=\Pi(a\otimes1)\) and \(\rho(b)=\Pi(1\otimes b)\) have commuting ranges. The normal extension of \(\pi\) still commutes with \(\rho(B)\). The symbol \(\odot\) denotes the algebraic tensor product. We seek the estimate
\begin{equation}\label{eq:bound}
 \left\|\sum_i\pi^{**}(a_i)\rho(b_i)\right\|
 \le\left\|\sum_i a_i\otimes b_i\right\|_{C_r^*(G_0)^{**}\minT B}
 \qquad(a_i\in C_r^*(G_0)^{**},\ b_i\in B).
\end{equation}
The Effros--Haagerup condition \((C'')\) requires this estimate in the universal representation of \(C_r^*(G_0)\minT B\) for every \(B\). It is equivalent to local reflexivity \cite{eh}. The canonical map in this formulation is written explicitly by Y.~Zhao and Z.~Dong \cite{zd}. We say that a reducing subrepresentation \emph{satisfies the bound} if it satisfies \eqref{eq:bound}.

In a unital algebra, the right coefficients of any finite test and the unit generate a separable subalgebra. Restricting the joint representation preserves the left action, and the minimal tensor product preserves isometric inclusions. It therefore suffices to treat separable unital right coefficient algebras. For nonunital \(B\), passage to the unitization \(\widetilde B\) is an isometric inclusion \((C_r^*(G_0)\minT B)^{**}\hookrightarrow(C_r^*(G_0)\minT\widetilde B)^{**}\). The two canonical maps agree on \(C_r^*(G_0)^{**}\odot B\): they agree on \(C_r^*(G_0)\odot B\), and both are normal in the left variable. The canonical bound for \(\widetilde B\) thus implies the bound for \(B\).

For the rest of this section, \(B\) is separable and unital. The representation \(\beta:B\to\mathcal B(\mathcal K)\) is the countable amplification of a faithful unital representation. The spatial representation \(\lambda\otimes\beta\) on \(\ell^2(G_0)\otimes\mathcal K\) is faithful. For each free ultrafilter \(\U\) on \(\mathbb N\), the Hilbert space ultraproduct is \(\mathscr H=\prod_{\U}(\ell^2(G_0)\otimes\mathcal K)\). The constant operator sequences \(\pi_\U(a)=[\lambda(a)\otimes1]\) and \(\rho_\U(b)=[1\otimes\beta(b)]\) act jointly on \(\mathscr H\) through the ultraproduct of the spatial representations of \(C_r^*(G_0)\minT B\). The implementing unitaries are \(U_g=\pi_\U(\lambda_g)\).

The canonical normal extension of the left action is \(\pi_\U^{**}:C_r^*(G_0)^{**}\to\pi_\U(C_r^*(G_0))''\). For a bounded net \(a_\alpha\in C_r^*(G_0)\) with \(a_\alpha\to x\) weak\(^*\), its value at \(x\) is the ultraweak limit of \(\pi_\U(a_\alpha)\). For \(x\in\ker\lambda^{**}\), the operator given by the action of \(\lambda^{**}(x)\) on each coordinate of the ultraproduct is zero. This coordinatewise action need not equal the normal extension \(\pi_\U^{**}(x)\).

\subsection{Failure of the bidual bound}
\begin{lem}\label{lem:orthogonality}
If \(\Pi\) fails \eqref{eq:bound}, there is a sequence of unit vectors \(\xi_j\in\ell^2(G_0)\otimes\mathcal K\), each of finite group-coordinate support, with the following property. For every subsequence \((\xi_{j_n})\) and every free ultrafilter \(\U\) on \(\mathbb N\), the corresponding vector is \(\xi=[\xi_{j_n}]_{\U}\in\mathscr H\). If a subspace \(\mathcal L\subseteq\mathscr H\) reduces the joint representation \(\pi_\U\cdot\rho_\U\) and the restriction to \(\mathcal L\) satisfies \eqref{eq:bound}, then
\begin{equation}\label{eq:orth}
 U_g\xi\perp\mathcal L \qquad(g\in G_0).
\end{equation}
\end{lem}
\begin{proof}
The product of the commuting actions is always continuous for the maximal tensor norm. Its failure to descend to the minimal tensor product is detected by the ideal \(J_B\) below, where
\[
\begin{gathered}
 J_B=\ker\big(C_r^*(G_0)^{**}\maxT B\longrightarrow C_r^*(G_0)^{**}\minT B\big),\qquad
 \sigma(a\otimes b)=\pi^{**}(a)\rho(b),\\
 \mathcal H_{J_B}=\overline{\operatorname{span}}\{\sigma(y)\eta:y\in J_B,\ \eta\in\mathcal H_\Pi\}.
\end{gathered}
\]
The universal property of the maximal tensor product determines \(\sigma\), and failure of the bound is equivalent to \(\mathcal H_{J_B}\ne0\) \cite{eh}. This is a reducing subspace on which a contractive approximate identity of \(J_B\) converges strongly to the identity. An intertwiner of two joint representations also intertwines the left bidual actions, by weak\(^*\) density of \(C_r^*(G_0)\) and normality of both extensions. Hence every intertwiner from a reducing subrepresentation on \(\mathcal H_{J_B}\) to a representation satisfying \eqref{eq:bound} vanishes. Indeed, if \(V\) is such an intertwiner and \((e_\alpha)\) is a contractive approximate identity of \(J_B\), then \(V\sigma(e_\alpha)=0\) on its domain and \(V\sigma(e_\alpha)\to V\) strongly.

Since \(\mathcal H_{J_B}\ne0\), it contains a unit vector \(v_\omega\) with joint vector state \(\omega\). There exist unit vectors \(\xi_j\) of finite group-coordinate support whose joint states for \(\lambda\otimes\beta\) converge pointwise to \(\omega\). Indeed, the convex hull of vector states in a faithful representation is weak\(^*\) dense in the state space. For each self-adjoint element the supremum of the vector expectations is the top of the spectrum, so this follows by separation. Countable amplification realizes finite convex combinations as vector states. Since \(C_r^*(G_0)\minT B\) is separable, the weak\(^*\) topology on its state space is metrizable. Thus a sequence of these vector states converges to \(\omega\). Each representing unit vector can be approximated within \(1/j\) by a unit vector \(\xi_j\) of finite group-coordinate support. This changes the \(j\)-th state by at most \(2/j\) in norm.

For every subsequence \((\xi_{j_n})\) and every free ultrafilter \(\U\), the joint state of \(\xi=[\xi_{j_n}]_{\U}\) is \(\omega\), since the states already converge pointwise along the original sequence. The cyclic subspace \(\mathcal H_\omega=\overline{\Pi(C_r^*(G_0)\minT B)v_\omega}\) lies in \(\mathcal H_{J_B}\). Its orthogonal projection commutes with \(\pi(C_r^*(G_0))\) and \(\rho(B)\), hence also with \(\pi(C_r^*(G_0))''=\pi^{**}(C_r^*(G_0)^{**})\). Thus \(\mathcal H_\omega\) reduces \(\sigma(C_r^*(G_0)^{**}\maxT B)\), and \(\sigma(e_\alpha)|_{\mathcal H_\omega}\to 1_{\mathcal H_\omega}\) strongly. For the restriction \(\Pi_\omega=\Pi|_{\mathcal H_\omega}\), the equality
\[
 \|(\pi_\U\cdot\rho_\U)(d)\xi\|^2
 =\omega(d^*d)=\|\Pi_\omega(d)v_\omega\|^2,\qquad
 d\in C_r^*(G_0)\minT B,
\]
determines an isometric intertwiner \(W:\mathcal H_\omega\to\mathscr H\) with \(Wv_\omega=\xi\). Its range is the cyclic subspace of \(\xi\). For the orthogonal projection \(Q\) onto \(\mathcal L\), \(QW:\mathcal H_\omega\to\mathcal L\) intertwines \(\Pi_\omega\) with the joint representation on \(\mathcal L\). Since \(\mathcal H_\omega\subseteq\mathcal H_{J_B}\) and the restriction to \(\mathcal L\) satisfies \eqref{eq:bound}, the preceding intertwiner argument implies \(QW=0\). As \(Q\) commutes with every \(U_g\), we have \(QU_g\xi=U_gQWv_\omega=0\), proving \eqref{eq:orth}.
\end{proof}

\subsection{Trace densities of separated blocks}
\begin{lem}\label{lem:diffuse}
Let \((\zeta_j)\) be a sequence of vectors of norm at most one and finite group-coordinate support in \(\ell^2(G_0)\otimes\mathcal K\). Suppose that \(\zeta_j=\sum_C\zeta_{j,C}\), where the blocks in each row have pairwise disjoint group-coordinate supports and \(\supp\zeta_{j,C}\subseteq C\). Let \(d_j\) be the minimum group distance between distinct nonzero block supports in row \(j\), with \(d_j=+\infty\) if the row has fewer than two nonzero blocks. Suppose that \(d_j\to\infty\) as \(j\to\infty\). If for some fixed \(k<\infty\) the blocks satisfy
\[
 \|(\zeta_{j,C})_x\|^2\le k t_{j,C}/N_C,\qquad
 t_{j,C}\ge0,\qquad \sum_Ct_{j,C}\le1 ,
\]
then the joint cyclic subrepresentation generated by \([\zeta_j]\) in the above ultraproduct satisfies \eqref{eq:bound}.
\end{lem}
\begin{proof}
For a single block, the vectors \(v_x=(\zeta_{j,C})_x\) have coordinates \(v_x=\sum_l c_{xl}e_l\) in an orthonormal basis of their span. In \(\ell^2(G_0)=L^2(L(G_0),\tau)\), \(d_l=\sum_x c_{xl}\lambda_x\). The vector functional on \(L(G_0)\) sends \(u\) to \(\sum_l\tau(d_l^*u d_l)\), so its trace density is \(a_{j,C}=\sum_l d_l d_l^*\). Its Fourier coefficient at \(s\) is
\[
 \tau(a_{j,C}\lambda_s^*)=
 \sum_{\substack{x,y\in C\\xy^{-1}=s}}\ \sum_l c_{xl}\overline{c_{yl}} .
\]
By Cauchy--Schwarz, the inner sum has absolute value at most \(\|v_x\|\|v_y\|\le k t_{j,C}/N_C\). There are exactly \(n_C(s)\) pairs in the outer sum. By Parseval's identity and Lemma~\ref{lem:energy}, we have
\begin{equation}\label{eq:l2}
 \|a_{j,C}\|_{2,\tau}^2
 \le(k t_{j,C}/N_C)^2\sum_s n_C(s)^2
 =(k t_{j,C}/N_C)^2\mathcal E(C)\le4k^2t_{j,C}^2 .
\end{equation}

The blocks are now placed in orthogonal copies, so their trace densities add, while separation of the original supports identifies the two joint functionals. Here \(\mathcal D=C_r^*(G_0)\minT B\) and \(\widehat{\mathcal D}=L(G_0)\minT B\), with \(\mathcal D\) embedded isometrically in \(\widehat{\mathcal D}\). In a fixed auxiliary space \(\ell^2(\Cc)\) with orthonormal basis \(e_C\), the amplified objects are
\[
 \widehat\zeta_j=\sum_C\zeta_{j,C}\otimes e_C,\qquad
 \widehat\Pi(x\otimes b)=x\otimes\beta(b)\otimes1
 \quad(x\in L(G_0),\ b\in B).
\]
Each row has only finitely many nonzero blocks. Disjointness of the original block supports implies \(\|\widehat\zeta_j\|=\|\zeta_j\|\le1\). The vectors \(\zeta_j\) and \(\widehat\zeta_j\) induce the functionals \(\varphi_j\) on \(\mathcal D\) and \(\widehat\varphi_j\) on \(\widehat{\mathcal D}\), respectively. For fixed \(s\in G_0,b\in B\), the difference of the two functionals at \(\lambda_s\otimes b\) is
\[
 \sum_{C\ne C'}\!
 \big\langle(\lambda_s\otimes\beta(b))\zeta_{j,C},\zeta_{j,C'}\big\rangle .
\]
For a finite sum \(d_0=\sum_{s\in F}\lambda_s\otimes b_s\) with \(F\ne\varnothing\), all cross terms vanish once the block separation exceeds \(\max_{s\in F}|s|\). Indeed, the right factor fixes the group coordinates and \(\lambda_s\) moves each coordinate a distance \(|s|\). Thus \(\varphi_j(d_0)=\widehat\varphi_j(d_0)\) for all sufficiently large \(j\). Both functionals have norm at most one, so
\[
 \limsup_{j\to\infty}
 \bigl|\varphi_j(d)-\widehat\varphi_j(d)\bigr|
 \le 2\|d-d_0\|\qquad(d\in C_r^*(G_0)\minT B).
\]
Such finite sums are norm dense in \(C_r^*(G_0)\minT B\), and hence the difference tends to zero on this algebra along the original sequence.

The pointwise ultralimit \(\Omega(d)=\lim_{j\to\U}\widehat\varphi_j(d)\) is a positive functional of norm at most one on \(\widehat{\mathcal D}\). Its restriction to \(\mathcal D\) is the joint functional of the original ultraproduct vector \(\zeta=[\zeta_j]\). In the orthogonal copies the left marginal has trace density \(a_j=\sum_Ca_{j,C}\). By \eqref{eq:l2} and the triangle inequality, we have
\[
 \|a_j\|_2\le 2k\sum_C t_{j,C}\le2k.
\]
The closed ball of radius \(2k\) in \(L^2(L(G_0),\tau)\) is weakly compact, so \((a_j)\) has a weak limit \(a\) along the same ultrafilter. The positive cone is weakly closed, and finiteness of the trace implies \(L^2\subset L^1\). Hence \(a\in L^1(L(G_0),\tau)_+\). For every fixed \(x\in L(G_0)\) we have
\[
 \Omega(x\otimes1)=\tau(ax),
\]
so the left marginal is normal.

The same normality passes to the cyclic representation. If \(\zeta=0\) the conclusion is immediate. Otherwise the cyclic vector \(v\) in the GNS representation of \(\Omega\) has norm \(\|\zeta\|\). The left action of \(L(G_0)\) is denoted by \(\pi_L\), and the right action by \(\rho_\Omega\). For every decreasing net of positive contractions \(x_\alpha\downarrow0\) in \(L(G_0)\), normality of \(x\mapsto\tau(ax)\) implies
\[
 \|\pi_L(x_\alpha)^{1/2}\pi_L(c)\rho_\Omega(b)v\|^2
 \le\|b\|^2\tau(a c^*x_\alpha c)\longrightarrow0
 \qquad(c\in L(G_0),\ b\in B).
\]
The vectors \(\pi_L(c)\rho_\Omega(b)v\) span a dense subspace. Since \(\|\pi_L(x_\alpha)^{1/2}\|\le1\), the square roots converge strongly to zero on the whole GNS space. Hence \(\pi_L(x_\alpha)\downarrow0\). By the monotone convergence criterion for normality, \(\pi_L\) is normal.

The resulting representation transfers the bound to the cyclic subspace of the original ultraproduct. The two product representations are \(\Pi_\U=\pi_\U\cdot\rho_\U\) and \(\Pi_\Omega=\pi_L\cdot\rho_\Omega\). On the cyclic spans in \(\mathcal H_\zeta=\overline{\Pi_\U(\mathcal D)\zeta}\) and \(\mathcal H_0=\overline{\Pi_\Omega(\mathcal D)v}\), the correspondence is
\[
 S\big(\Pi_\U(d)\zeta\big)=\Pi_\Omega(d)v\qquad(d\in \mathcal D).
\]
Both sides have squared norm \(\Omega(d^*d)\), so the correspondence is isometric. Its range is dense in \(\mathcal H_0\), and it extends to a unitary intertwining the left and right actions. The projection onto \(\mathcal H_0\) commutes with \(\pi_L(C_r^*(G_0))\) and \(\rho_\Omega(B)\). Since \(C_r^*(G_0)\) is ultraweakly dense in \(L(G_0)\) and \(\pi_L\) is normal, the projection also commutes with \(\pi_L(L(G_0))\). Moreover, \(\mathcal H_0\) contains \(v\), so it is the entire GNS space of \(\Omega\).

The original cyclic subspace reduces \(\pi_\U(C_r^*(G_0))\) and consequently \(\pi_\U^{**}(C_r^*(G_0)^{**})\). By uniqueness of the normal extensions, the intertwining equality on \(C_r^*(G_0)\) implies
\[
 S\,\pi_\U^{**}(x)|_{\mathcal H_\zeta}\,S^*=\pi_L(\lambda^{**}(x))
 \qquad (x\in C_r^*(G_0)^{**}).
\]
Consequently, for \(z=\sum_i x_i\otimes b_i\in C_r^*(G_0)^{**}\odot B\), we have
\[
 S\left.\left(\sum_i\pi_\U^{**}(x_i)\rho_\U(b_i)\right)\right|_{\mathcal H_\zeta}S^*
   =\Pi_\Omega\big((\lambda^{**}\otimes{\rm id}_B)(z)\big).
\]
The right side factors through the contractive \(*\)-homomorphism \(C_r^*(G_0)^{**}\minT B\to L(G_0)\minT B\) followed by a representation of \(\widehat{\mathcal D}\). Its norm is therefore at most \(\|z\|_{\min}\). This proves \eqref{eq:bound} on the specified subspace \(\mathcal H_\zeta\).
\end{proof}

\subsection{A single sequence of supports of positive mass}
\begin{prop}\label{prop:mass}
If \eqref{eq:bound} fails for \(\Pi\), then for every sequence \((\xi_j)\) as in Lemma~\ref{lem:orthogonality} there exist finite coordinate sets \(Y_j\) satisfying \eqref{eq:support} with \(\|1_{Y_j}\xi_j\|^2\ge3/4\) for every \(j\).
\end{prop}
\begin{proof}
If, for some \(g\in G_0\) and some fixed \(k<\infty\), the vectors \((\lambda_g\otimes1)\xi_j\) retain a mass bounded away from zero on blocks lying in distinct relator graphs of girth tending to infinity, at pairwise distances tending to infinity, and with point masses at most \(k\) times the mass of \(V_C\) before restriction, divided by \(N_C\), then these blocks satisfy the hypotheses of Lemma~\ref{lem:diffuse}. Their restrictions represent a nonzero ultraproduct vector, whose cyclic subrepresentation satisfies \eqref{eq:bound}. By \eqref{eq:orth}, this vector is orthogonal to \(U_g[\xi_j]\), while their inner product equals the retained mass and is therefore positive.

The coordinate masses are \(p_j(x)=\|(\xi_j)_x\|^2\) and \(p_j^g(x)=p_j(g^{-1}x)\). For a set \(E\), \(p_j^g(E)=\sum_{x\in E}p_j^g(x)\), and \(t_{j,C}^g=p_j^g(V_C)\). For \(g\in G_0\) and an integer \(k\ge1\), the vertices at or below the relative density threshold in the large graphs form the set
\[
 E_j^g(Q,k)=
 \bigcup_{\substack{C\in\Cc\\ h_C>Q}}\{x\in V_C:N_Cp_j^g(x)\le k t_{j,C}^g\}.
\]
We claim that
\begin{equation}\label{eq:mass}
 \lim_{Q\to\infty}\left(\limsup_{j\to\infty}p_j^g\bigl(E_j^g(Q,k)\bigr)\right)=0 .
\end{equation}
If this fails, the left side is positive because the upper limit decreases with \(Q\). For any \(\epsilon>0\) smaller than this limit, there are arbitrarily large \(j\) with \(p_j^g(E_j^g(Q,k))>\epsilon\) for each fixed \(Q\). Hence there exist \(Q_n\to\infty\) and strictly increasing \(j_n\) such that \(p_{j_n}^g(E_{j_n}^g(Q_n,k))>\epsilon\). On this subsequence, we have
\[
 X_n=E_{j_n}^g(Q_n,k)\cap\bigcup_{h_C>Q_n} C^\circ,\qquad
 \zeta_n=(1_{X_n}\otimes1)(\lambda_g\otimes1)\xi_{j_n}.
\]
Since \(C^\circ\subset V_C\) and the sets \(V_C\) are disjoint, for every \(C\) with \(h_C>Q_n\) we have \(X_n\cap V_C=\{x\in C^\circ:N_Cp_{j_n}^g(x)\le k t_{j_n,C}^g\}\). For \(Q_n>h_O\), the mass on \(E_{j_n}^g(Q_n,k)\setminus X_n\subset\bigcup_{h_C>Q_n}(C\setminus C^\circ)\) satisfies
\[
 p_{j_n}^g(E_{j_n}^g(Q_n,k)\setminus X_n)
 \le \sum_{h_C>Q_n}\frac{k\,t_{j_n,C}^g}{N_C}|C\setminus C^\circ|
 \le k e_{Q_n},
 \qquad \sum_Ct_{j_n,C}^g=1 .
\]
Each block satisfies the pointwise bound with the original mass parameter \(t_{j_n,C}^g\) and the same \(k\). Distinct blocks are separated by more than \(5Q_n/24\). For any free ultrafilter \(\U\), the sequences \((\zeta_n)\) and \((\xi_{j_n})\) represent vectors in the same Hilbert space ultraproduct over the rows \(j_n\). By Lemma~\ref{lem:diffuse}, the bound holds on the joint cyclic subrepresentation generated there by \([\zeta_n]\). At the same time, we have
\[
 \langle[\zeta_n],U_g[\xi_{j_n}]\rangle
 =\lim_{n\to\U} p_{j_n}^g(X_n)\ge\epsilon.
\]
The hypotheses of Lemma~\ref{lem:orthogonality} hold for this subsequence and this ultrafilter. By \eqref{eq:orth}, \(U_g[\xi_{j_n}]\) is orthogonal to the cyclic subspace of \([\zeta_n]\), contradicting the positive lower bound. This proves \eqref{eq:mass}.

The argument now returns to the original sequence. The subsequence in the contradiction argument may depend on \((g,k)\). Its conclusion \eqref{eq:mass} is an ordinary limsup estimate on the original sequence. The set \(G_0\times\mathbb N_{>0}\) is enumerated as \((g_i,k_i)_{i\ge1}\), with \(\epsilon_i>0\) and \(\sum_i\epsilon_i<1/4\). To control the total mass removed from each row, the \(i\)-th deletion begins only at row \(J_i\). For each \(i\), \eqref{eq:mass} ensures the first inequality below for some \(Q_i>h_O\). With this \(Q_i\) fixed, the second inequality holds for all sufficiently large \(J_i\), so there is a strictly increasing sequence of indices \(J_i\ge i\) for which both inequalities hold
\[
 \limsup_{j\to\infty}p_j^{g_i}\!\left(E_j^{g_i}(Q_i,k_i)\right)<\epsilon_i/2,
 \qquad
 \sup_{j\ge J_i}p_j^{g_i}\!\left(E_j^{g_i}(Q_i,k_i)\right)\le\epsilon_i .
\]
The cutoff and the supports are
\[
 n(j)=\max(\{0\}\cup\{i:J_i\le j\}),\qquad
 Y_j=\supp p_j\ \setminus\
          \bigcup_{i=1}^{n(j)}g_i^{-1}E_j^{g_i}(Q_i,k_i).
\]
Then \(n(j)\to\infty\), and in every row
\[
 p_j(Y_j)\ge 1-\sum_{i=1}^{n(j)}
       p_j^{g_i}\!\left(E_j^{g_i}(Q_i,k_i)\right)\ge 3/4 .
\]
If \(j\ge J_i,\ h_C>Q_i\), every point in \(g_iY_j\cap V_C\) has mass strictly greater than \(k_it_{j,C}^{g_i}/N_C\), and their total mass is at most \(t_{j,C}^{g_i}\). If the latter is zero, the set is empty. In both cases,
\[
 |g_iY_j\cap V_C|\le N_C/k_i.
\]

For any integer radius \(L\ge0\) and any \(\epsilon>0\), an integer \(k>2|B_L|/\epsilon\) suffices. The index set \(I=\{i:k_i=k,\ g_i\in B_L\}\) is finite. Here \(J_*=\max_{i\in I}J_i\), and by \eqref{eq:shallow} there is a threshold \(T_*\ge\max_{i\in I}Q_i\) with \(e_{T_*}<\epsilon/2\). Since \(\Nbh_L(Y_j)=\bigcup_{g\in B_L}gY_j\), and since \(|C\setminus V_C|/N_C\le e_T\) for \(h_C>T\), we have simultaneously for every \(j\ge J_*\) and every \(T\ge T_*\)
\[
 \Delta_{j,L}(T)\le e_T+\frac{|B_L|}{k}<\epsilon .
\]
This proves \eqref{eq:support}. The thresholds \(J_*,T_*\) may depend on \(L,\epsilon\). The sequence \(Y_j\) is the same throughout.
\end{proof}

\section{Compression and local reflexivity}\label{sec:bidual}
The sparse supports determine a nuclear algebra of coordinate matrices and hence a minimal tensor norm bound on the compressed space. Compressing to finite unions of translates then passes the bound to their closed span for every coefficient in \(C_r^*(G_0)^{**}\).
\begin{prop}\label{prop:corner}
In the Hilbert space ultraproduct of the spatial product representations above, a sequence \((Y_j)\) satisfying \eqref{eq:pa} determines the projection \(P=[1_{Y_j}\otimes1_{\mathcal K}]\). For this projection, the subspace
\[
 Z=\overline{\operatorname{span}}\{U_s P\mathscr H:s\in G_0\}
\]
reduces the joint representation, and \eqref{eq:bound} holds on \(Z\) for all left coefficients \(a_i\in C_r^*(G_0)^{**}\).
\end{prop}
\begin{proof}
The proof uses the nuclearity of the uniform Roe algebra \(C_u^*(X)\) of the disjoint union of the coordinate sets. If \(\{j:Y_j=\varnothing\}\in\U\), then \(P=0\) and the assertion follows. Otherwise the empty rows are discarded. On \(X=\bigsqcup_j(\{j\}\times Y_j)\) the controlled sets are the subsets of
\[
 E_R=\{((j,x),(j,y)):x,y\in Y_j,\ d(x,y)\le R\},\qquad R<\infty .
\]
Each \(E_R\)-ball has at most \(|B_R(G_0)|\) elements. On \(\ell^2(X)=\bigoplus_j\ell^2(Y_j)\) the operators supported in \(E_R\) are exactly the bounded sequences of row matrices of propagation at most \(R\). Their norm closure over all \(R\) is the uniform Roe algebra \(\mathcal R=C_u^*(X)\).

For \(R\) and \(\eta>0\), the measures and radius \(S\) are those of \eqref{eq:pa}. The unit vectors \(\theta_{j,x}=\delta_j\otimes\sqrt{\mu_{j,x}}\) in \(\ell^2(\mathbb N)\otimes\ell^2(G_0)\) satisfy
\[
 \|\theta_{j,x}-\theta_{j,y}\|_2^2\le\|\mu_{j,x}-\mu_{j,y}\|_1\le\eta
 \qquad(d(x,y)\le R).
\]
Vectors in different rows are orthogonal, as are vectors in one row at distance greater than \(2S\). Thus their nonzero inner products are supported in \(E_{2S}\). By Sako's Hilbert space criterion, \(X\) has property~A. His nuclearity theorem for uniformly locally finite coarse spaces then implies nuclearity of \(\mathcal R=C_u^*(X)\) \cite{sako}.

Nuclearity of \(\mathcal R\) implies the product bound after compression to \(P\mathscr H\). The representation \(\kappa:\mathcal R\to\mathcal B(P\mathscr H)\) acts by rowwise amplification. Its range generates the von Neumann algebra \(\mathcal M=\kappa(\mathcal R)''\). Each compression \(PU_sP\) on \(P\mathscr H\) lies in \(\kappa(\mathcal R)\), since its row matrices have propagation at most \(|s|\). The right action \(\rho_P=\rho_\U|_{P\mathscr H}\) commutes with \(\mathcal M\).

Since \(\mathcal R\) is nuclear, the commuting representations \(\kappa\) and \(\rho_P\) extend jointly to a representation \(\Pi_{\mathcal R}=\kappa\cdot\rho_P\) of \(\mathcal R\minT B\). The canonical inclusions of the factors are \(i_{\mathcal R}\) and \(i_B\). For \(x\in\mathcal R^{**}\) and \(b\in B\), we have
\[
 j_{\mathcal R,B}(x\otimes b)=i_{\mathcal R}^{**}(x)i_B(b)\in (\mathcal R\minT B)^{**}.
\]
Uniqueness of the normal extension implies \(\Pi_{\mathcal R}^{**}i_{\mathcal R}^{**}=\kappa^{**}\), so
\[
 \Pi_{\mathcal R}^{**}\bigl(j_{\mathcal R,B}(x\otimes b)\bigr)=\kappa^{**}(x)\rho_P(b).
\]
Since \(\mathcal R\) is nuclear, it is exact and hence locally reflexive \cite{kirchberg-icm}. Condition \((C'')\) therefore extends \(j_{\mathcal R,B}\) contractively to \(\mathcal R^{**}\minT B\). The kernel of the normal surjection \(\kappa^{**}:\mathcal R^{**}\to \mathcal M\) is a central summand. Inverting \(\kappa^{**}\) on the complementary summand determines a \(*\)-homomorphic section \(\iota:\mathcal M\to\mathcal R^{**}\). The composition of \(\Pi_{\mathcal R}^{**}\circ j_{\mathcal R,B}\) with \(\iota\otimes{\rm id}_B\) is a contractive \(*\)-homomorphism
\begin{equation}\label{eq:mult}
 m:\mathcal M\minT B\longrightarrow\mathcal B(P\mathscr H),\qquad
 m(y\otimes b)=y\rho_P(b).
\end{equation}

Finite sets of translates carry this bound from \(P\mathscr H\) to their closed span \(Z\). Left translation permutes the subspaces \(U_sP\mathscr H\), and the right action commutes with both \(U_s\) and \(P\). Their closed span \(Z\) therefore reduces the joint representation and the normal left action. The orthogonal projection onto \(Z\) is \(Q_Z\). To use \eqref{eq:mult} on \(Z\), we first compress to finitely many translates. On each row we partition their union so that points belonging to several translates are counted once. For a nonempty finite subset \(F=\{s_1,\ldots,s_d\}\subset G_0\), this ordering specifies the pieces and their projections
\[
 E_{i,j}=s_iY_j\setminus\bigcup_{k<i}s_kY_j,\qquad
 P_i=[1_{s_i^{-1}E_{i,j}}\otimes1]\le P,\qquad
 Q_F=[1_{\cup_{s\in F}sY_j}\otimes1].
\]
On \(P\mathscr H\) we have \(P_i\in\kappa(\mathcal R)\), since the rowwise diagonal matrices have propagation zero. The row operator is
\[
 V_F:(P\mathscr H)^d\longrightarrow\mathscr H,\qquad
 V_F(\zeta_i)=\sum_i U_{s_i}P_i\zeta_i .
\]
Its columns have orthogonal ranges, so \(V_F^*V_F=\operatorname{diag}(P_1,\ldots,P_d)\) and \(V_FV_F^*=Q_F\). Thus \(V_F\) is a partial isometry. The range of \(Q_F\) is the sum of the finitely many subspaces \(U_sP\mathscr H\). As \(F\) increases by inclusion, \(Q_F\) converges strongly to \(Q_Z\).

The compression is \(\Psi_F(x)=V_F^*\pi_\U^{**}(x)V_F\). This map is completely positive and contractive. For every \(g\in G_0\), we have
\[
 (\Psi_F(\lambda_g))_{i k}
 =P_i(PU_{s_i^{-1}gs_k}P)P_k\in \mathcal M .
\]
The group unitaries linearly span a norm-dense subspace of \(C_r^*(G_0)\). By Goldstine's theorem, every \(x\in C_r^*(G_0)^{**}\) is the weak\(^*\) limit of a bounded net from this algebra. Normality of \(\pi_\U^{**}\) and ultraweak closedness of \(M_d(\mathcal M)\) imply \(\Psi_F(x)\in M_d(\mathcal M)\). This use of the normal extension of the ultraproduct representation includes \(x\in\ker\lambda^{**}\).

The product map is \(T_\U(x\otimes b)=\pi_\U^{**}(x)\rho_\U(b)\), initially a \(*\)-homomorphism on the algebraic tensor product. Since \(V_F\) intertwines the right actions, on each elementary tensor we have
\[
 V_F^*T_\U(x\otimes b)V_F
 =\Psi_F(x)\operatorname{diag}(\rho_P(b),\ldots,\rho_P(b)).
\]
Thus on \(C_r^*(G_0)^{**}\odot B\) the compression agrees with \(m^{(d)}\circ(\Psi_F\otimes{\rm id}_B)\). This composition is completely positive and contractive on the minimal tensor product under the identification \(M_d(\mathcal M)\minT B=M_d(\mathcal M\minT B)\). Since \(Q_F=V_FV_F^*\) and \(V_F\) is a partial isometry, for every \(z\in C_r^*(G_0)^{**}\odot B\) we obtain
\begin{equation}\label{eq:compression}
 \begin{aligned}
 \|Q_FT_\U(z)Q_F\|
 &=\|V_F(V_F^*T_\U(z)V_F)V_F^*\|\\
 &\le\|V_F^*T_\U(z)V_F\|\le\|z\|_{\min}.
 \end{aligned}
\end{equation}
For fixed \(z\), \(T_\U(z)\) is a finite sum of bounded operators. Since \(Q_F\) increases strongly to \(Q_Z\), the compressions \(Q_FT_\U(z)Q_F\) converge strongly to \(Q_ZT_\U(z)Q_Z\). The bound in \eqref{eq:compression} passes to this limit. As \(Z\) reduces \(T_\U(z)\), we conclude that \(\|T_\U(z)|_Z\|\le\|z\|_{\min}\).
\end{proof}

\begin{rem}\label{rem:singular}
For \(G=\mathbb Z\) and \(\mathcal K=\mathbb C\), the intervals \(Y_j=\{1,\ldots,j\}\) satisfy \eqref{eq:pa}. Indeed, the uniform measure on \(\{x,\ldots,x+m-1\}\) has \(\ell^1\)-variation at most \(2R/m\) when \(x\) moves by at most \(R\). The normalized vectors \(v_j=j^{-1/2}\sum_{n=1}^j\delta_n\) represent the ultraproduct vector \(v=[v_j]\). Since \(\|\lambda_1v_j-v_j\|^2=2/j\), we have \(U_1v=v\). The spectral projection \(p=\mathbf1_{\{1\}}(\lambda_1)\in C_r^*(\mathbb Z)^{**}\) satisfies \(\lambda^{**}(p)=0\) because the bilateral shift has no invariant vector in \(\ell^2(\mathbb Z)\) other than zero. Normal functional calculus implies \(\pi_\U^{**}(p)v=v\), and \(Pv=v\). Hence
\[
 P\pi_\U^{**}(p)Pv=v\ne0.
\]
\end{rem}

\begin{thm}\label{thm:graphical}
For the graphical group \(G_0\) constructed in Section~\ref{sec:group}, the reduced group \(C^*\)-algebra \(C_r^*(G_0)\) is locally reflexive and nonexact.
\end{thm}
\begin{proof}
By Proposition~\ref{prop:nonexact}, \(C_r^*(G_0)\) is nonexact. For local reflexivity, the Effros--Haagerup criterion reduces the proof to \eqref{eq:bound}.

Suppose that \eqref{eq:bound} fails for a representation of \(C_r^*(G_0)\minT B\) with \(B\) separable and unital. By Lemma~\ref{lem:orthogonality}, there are unit vectors \(\xi_j\in\ell^2(G_0)\otimes\mathcal K\) with the orthogonality property \eqref{eq:orth}. By Proposition~\ref{prop:mass}, there is a single sequence \((Y_j)\) satisfying \eqref{eq:support} for every \(L\), with \(p_j(Y_j)\ge3/4\) in every row. By Proposition~\ref{prop:lift}, this sequence has uniform property~A. For any free ultrafilter \(\U\), the witness vector is \(\xi=[\xi_j]_{\U}\). In this ultraproduct, \eqref{eq:bound} holds on the reducing subspace \(Z\) generated by the translates of \(P\mathscr H\), by Proposition~\ref{prop:corner}. For \(g=e\), \eqref{eq:orth} asserts that \(\xi\perp Z\), so \(Q_Z\xi=0\). Since \(P\le Q_Z\), the lower bound on the mass implies
\[
 \tfrac34\le\lim_{j\to\U} p_j(Y_j)=\|P\xi\|^2
 \le\|Q_Z\xi\|^2=0 .
\]
This proves \eqref{eq:bound} for every nondegenerate representation with separable unital \(B\), and hence for every unital \(B\) by the reduction in Section~\ref{sec:failure}.

It remains to obtain the canonical estimate in \((C_r^*(G_0)\minT B)^{**}\). Here \(\mathcal D=C_r^*(G_0)\minT B\), with universal representation \(\Pi_u\) and associated commuting representations \(\pi_u,\rho_u\). The unital inclusions \(i_1:a\mapsto a\otimes1\) and \(i_2:b\mapsto1\otimes b\) satisfy \(j_{C_r^*(G_0),B}(x\otimes b)=i_1^{**}(x)i_2(b)\in \mathcal D^{**}\). Uniqueness of the normal extension implies \(\Pi_u^{**}i_1^{**}=\pi_u^{**}\), and \(\Pi_u^{**}\) is faithful on \(\mathcal D^{**}\). In particular, \(\Pi_u\) satisfies the bound just proved for arbitrary representations. For every \(z=\sum_i a_i\otimes b_i\in C_r^*(G_0)^{**}\odot B\) we obtain
\begin{equation}\label{eq:final}
 \|j_{C_r^*(G_0),B}(z)\|_{(C_r^*(G_0)\minT B)^{**}}
 =\left\|\sum_i\pi_u^{**}(a_i)\rho_u(b_i)\right\|
 \le\|z\|_{C_r^*(G_0)^{**}\minT B}.
\end{equation}
For nonunital \(B\) the inclusions into the unitizations in Section~\ref{sec:failure} produce the same bound. By \((C'')\), \(C_r^*(G_0)\) is locally reflexive.
\end{proof}

\section{A finitely presented Gromov example}\label{sec:finite}
The presentation of \(G_0\) in Section~\ref{sec:group} is recursive and uses a finite alphabet. Aanderaa's form of Higman's embedding theorem realizes \(G_0\) as a subgroup of a finitely presented group. Local reflexivity of the reduced group \(C^*\)-algebra is preserved by the amalgamated free products and HNN extensions in that construction.

\begin{lem}\label{lem:hnn}
Let \(L\le V_1\) and \(L\le V_2\). If \(C_r^*(V_1)\) and \(C_r^*(V_2)\) are locally reflexive, then so is \(C_r^*(V_1*_L V_2)\). If \(C_r^*(V)\) is locally reflexive and \(W\) is an HNN extension of \(V\), then \(C_r^*(W)\) is locally reflexive.
\end{lem}
\begin{proof}
Let \(A_i=C_r^*(V_i)\) and \(D=C_r^*(L)\), and let \(E_i:A_i\to D\) be the conditional expectation obtained by restricting Fourier coefficients to \(L\). If \(\tau_{A_i}\) and \(\tau_D\) denote the canonical traces, then \(\tau_D\circ E_i=\tau_{A_i}\). Faithfulness of \(\tau_{A_i}\) implies faithfulness of \(E_i\). By the normal form for amalgamated free products,
\begin{equation}\label{eq:amalgam}
 C_r^*(V_1*_L V_2)\cong (A_1,E_1)*_D(A_2,E_2).
\end{equation}

Let \(A=A_1\oplus A_2\), and let \(\eta:A\to A\) be the unital completely positive map
\[
 \eta(a_1,a_2)=(E_2(a_2),E_1(a_1)).
\]
Let \(X\) be the GNS \(A\)-correspondence of \(\eta\), with cyclic vector \(\xi=1\otimes 1\). Then \(\langle\xi,\xi\rangle_A=1_A\), so \(X\) is full. The left action is unital, and it is faithful:
\[
 aX=0\implies\eta(a^*a)=\langle a\xi,a\xi\rangle_A=0\implies a=0,
\]
where the last implication uses faithfulness of \(E_1\) and \(E_2\). A direct sum of locally reflexive \(C^*\)-algebras is locally reflexive, so \(A\) is locally reflexive. By \cite{zd}, the Toeplitz--Pimsner algebra \(\mathcal T(X)\) is locally reflexive. By \cite{ds}, the reduced free product in \eqref{eq:amalgam} is a quotient of a \(C^*\)-subalgebra of \(\mathcal T(X)\). Local reflexivity passes to \(C^*\)-subalgebras and to quotients \cite{zd}, so \(C_r^*(V_1*_L V_2)\) is locally reflexive.

For the second assertion, let \(\theta:H\to V\) be injective and let
\[
 W=\langle V,t\mid t^{-1}ht=\theta(h)\ (h\in H)\rangle
\]
be the corresponding HNN extension. Let \(\varepsilon:W\to\mathbb Z\) be the exponent-sum homomorphism determined by \(\varepsilon(t)=1\) and \(\varepsilon|_V=0\), and let \(N=\ker\varepsilon\). The quotient of the Bass--Serre tree by \(N\) is the line \(\mathbb Z\): the standard vertex and edge stabilizers lie in \(N\), so the \(N\)-orbits of cosets are indexed by \(\varepsilon\), and each edge joins two consecutive values of \(\varepsilon\). The vertex group at height \(j\) is \(t^jVt^{-j}\). By Britton's normal form, \(N=\bigcup_{m\ge0}N_m\), where \(N_m\) is the iterated amalgam of \(\{t^jVt^{-j}:|j|\le m\}\) along the edge groups of the segment \([-m,m]\). By the first assertion, each \(C_r^*(N_m)\) is locally reflexive. The inclusions \(C_r^*(N_m)\hookrightarrow C_r^*(N_{m+1})\) are isometric and \(\mathbb C[N]\subset\bigcup_m C_r^*(N_m)\), so
\[
 C_r^*(N)=\overline{\bigcup_{m\ge0}C_r^*(N_m)}.
\]
Thus \(C_r^*(N)\) is locally reflexive \cite{zd}. The section \(1\mapsto t\) splits \(\varepsilon\), so
\[
 C_r^*(W)\cong C_r^*(N)\rtimes_{\operatorname{Ad}t,r}\mathbb Z.
\]
Since \(\mathbb Z\) is amenable, \(C_r^*(W)\) is locally reflexive \cite{zd}.
\end{proof}

\begin{prop}\label{prop:fp-embedding}
Let \(S\) be a finitely generated recursively presented group with \(C_r^*(S)\) locally reflexive. Then there is a finitely presented group \(\Gamma\) such that \(S\le\Gamma\) and \(C_r^*(\Gamma)\) is locally reflexive.
\end{prop}
\begin{proof}
Let \(S=\langle X\mid R\rangle\) with \(X\) finite and \(R\) recursively enumerable. For each \(x\in X\), let \(\bar{x}\) be a new letter, and let the alphabet be \(X\cup\{\bar{x}:x\in X\}\). Every relator in \(R\) is rewritten as a positive word on this alphabet by replacing each \(x^{-1}\) with \(\bar{x}\). Let \(R^+\) consist of these words together with \(x\bar{x}\) and \(\bar{x}x\) for every \(x\in X\). Let \(m\) be the cardinality of this alphabet, let \(T\) be a Turing machine that accepts precisely the words in \(R^+\), and let \(B_T\) be the associated finitely presented Boone--Britton group \cite{aanderaa}.

The algebra \(C_r^*(B_T)\) is locally reflexive. Let \(G_2\) be the group in Britton's construction before the stable letters \(t\) and \(k\) are adjoined \cite{britton}. Then \(G_2*\langle z\rangle\) is an HNN extension with stable letter \(z\), and the associated subgroups are free. Its base is obtained from the free group
\[
 F=\langle y,(\ell_i)_i\rangle*\langle x,(r_i)_i\rangle*\langle(p_a)_a\rangle
\]
by HNN extensions, one for each tape letter \(s_b\). Conjugation by \(s_b\) implements the isomorphism of free subgroups determined by
\begin{equation}\label{eq:britton}
 \bigl(y,(\ell_i)_i,x^2,(xr_ix)_i\bigr)
 \longmapsto
 \bigl(y^2,(y\ell_i y)_i,x,(r_i)_i\bigr).
\end{equation}
Both ordered families freely generate their subgroups. In the free factor \(\langle y,(\ell_i)_i\rangle\), the assignment \(y\mapsto y\), \(\ell_i\mapsto y\ell_i y\) extends to an automorphism, and \(\{y^2\}\cup\{\ell_i\}_i\) is a free basis of a subgroup. The same holds in \(\langle x,(r_i)_i\rangle\). Thus both sides of \eqref{eq:britton} are free bases, and \(\{(p_a)_a\}\) is a free basis of the remaining factor. For \(F\) free, \(C_r^*(F)\) is exact and therefore locally reflexive. By Lemma~\ref{lem:hnn}, \(C_r^*(G_2*\langle z\rangle)\) is locally reflexive. Hence its \(C^*\)-subalgebra \(C_r^*(G_2)\) is locally reflexive. The group \(B_T\) is obtained by adjoining first \(t\) and then \(k\) through HNN extensions \cite{aanderaa}, so \(C_r^*(B_T)\) is locally reflexive.

Let \(G_4=B_T*S\). By Lemma~\ref{lem:hnn}, applied to the amalgam over the trivial subgroup, \(C_r^*(G_4)\) is locally reflexive. As in \cite{aanderaa}, let \(G_5\) be obtained from \(G_4\) by adjoining stable letters \(b_1,\ldots,b_m\), let \(G_6\) be obtained from \(G_5\) by adjoining \(d\), and let \(G_7\) be obtained from \(G_6\) by adjoining \(p\). The associated subgroups of each \(b_i\) lie in \(G_4\), so these letters may be adjoined successively. At each step the base embeds by Britton's normal form. By Lemma~\ref{lem:hnn}, \(C_r^*(G_7)\) is locally reflexive. The group \(G_7\) is finitely presented and contains \(S\) as a subgroup \cite{aanderaa}.
\end{proof}

\begin{thm}\label{thm:main}
There exists a finitely presented discrete group \(\Gamma\) whose word metric admits no coarse embedding into a Hilbert space and for which \(C_r^*(\Gamma)\) is locally reflexive and nonexact.
\end{thm}
\begin{proof}
Let \((\Theta_n)\) and the labelings be those of Lemmas~\ref{lem:graphs} and~\ref{lem:energy}, and let \(\widehat{\Sigma}\supseteq\Sigma\) consist of one representative of each inverse pair in the full finite alphabet of refined labels, with \(\Sigma\) as in Section~\ref{sec:group}. For each \(n\), let the spanning tree of \(\Theta_n\) be the breadth-first search tree rooted at the vertex of least index, with neighbors of equal depth taken in increasing index order. The fundamental cycle of each non-tree edge traverses that edge from the endpoint of smaller index to the endpoint of larger index and returns along the tree. Let \(R_n\) be the finite set of these cycle labels. The graphs and labelings of Section~\ref{sec:group} are recursive, and this rule depends only on \(n\), so \(\bigcup_n R_n\) is recursively enumerable. These cycles normally generate every closed-path relator. Let \(U=\widehat{\Sigma}\setminus\Sigma\). Since every relator is a word in \(F(\Sigma)\), we have
\[
 S=\bigl\langle\widehat{\Sigma}\bigm|\textstyle\bigcup_n R_n\bigr\rangle=G_0*F(U),
\]
where \(F(U)\) is the free group on the unused generators. By Theorem~\ref{thm:graphical} and Lemma~\ref{lem:hnn}, \(C_r^*(S)\) is locally reflexive. Let \(\Gamma\) be a finitely presented overgroup of this \(S\), as given by Proposition~\ref{prop:fp-embedding}. Then \(C_r^*(\Gamma)\) is locally reflexive and \(G_0\le S\le\Gamma\).

The inclusion \(G_0\hookrightarrow\Gamma\) is Lipschitz for the word metrics. Since every finite ball in \(\Gamma\) has finite inverse image in \(G_0\), the inclusion has a proper lower control and is a coarse embedding. A coarse embedding of \(\Gamma\) into a Hilbert space would restrict to \(G_0\), contradicting Proposition~\ref{prop:nonexact}. By \cite{ozawa}, \(C_r^*(\Gamma)\) is nonexact.
\end{proof}

\medskip
\noindent
\begin{tabular*}{\linewidth}{@{}l@{\extracolsep{\fill}}l@{}}
Yafei Zhao & Zhe Dong\\
Department of Mathematics & School of Mathematical Sciences\\
Zhejiang International Studies University & Zhejiang University\\
Hangzhou 310023, China & Hangzhou 310027, China\\
E-mail address: \href{mailto:yfzhao@zisu.edu.cn}{yfzhao@zisu.edu.cn} &
E-mail address: \href{mailto:dongzhe@zju.edu.cn}{dongzhe@zju.edu.cn}\\
& Corresponding author.
\end{tabular*}

\end{document}